\documentclass[11pt,a4paper,reqno]{amsart}

\usepackage[a4paper,
            textwidth=15.5cm,
            textheight=23.4cm,
            hcentering,
            vcentering,
            headheight=14pt,
            headsep=0.6cm,
            footskip=1.1cm]{geometry}

\usepackage[T1]{fontenc}
\usepackage[utf8]{inputenc}
\usepackage{amsmath,amsthm,amssymb,mathpazo}

\usepackage{microtype,booktabs,xcolor}
\definecolor{linkblue}{RGB}{0,51,128}
\usepackage[colorlinks=true,
            linkcolor=linkblue,
            citecolor=linkblue,
            urlcolor=linkblue,
            pdfusetitle,
            bookmarksnumbered]{hyperref}
\allowdisplaybreaks[1]
\numberwithin{equation}{section}

\theoremstyle{plain}
\newtheorem{theorem}{Theorem}[section]
\newtheorem{proposition}[theorem]{Proposition}
\newtheorem{lemma}[theorem]{Lemma}
\newtheorem{corollary}[theorem]{Corollary}
\newtheorem{mainresult}{Theorem}

\newcommand{\OO}{\mathcal O}
\newcommand{\RR}{\mathcal R}
\newcommand{\JJ}{\mathcal J}
\newcommand{\QQ}{\mathcal Q}
\newcommand{\II}{\mathcal I}
\newcommand{\FF}{\mathbf F}
\newcommand{\W}{\wedge}
\newcommand{\RG}{R\Gamma}
\newcommand{\RH}{R\operatorname{Hom}}
\newcommand{\cok}{\operatorname{coker}}
\newcommand{\Fitt}{\operatorname{Fitt}}
\newcommand{\Soc}{\operatorname{Soc}}
\newcommand{\Sym}{\operatorname{Sym}}
\newcommand{\Pic}{\operatorname{Pic}}
\newcommand{\Kosz}{\operatorname{Kosz}}
\newcommand{\mm}{\mathfrak m}
\DeclareMathOperator{\Spec}{Spec}
\DeclareMathOperator{\im}{im}
\DeclareMathOperator{\rk}{rank}
\newcommand{\PP}{\mathbb P}
\newcommand{\paperitem}[2]{\bibitem{#2}}
\newcommand{\widestlabel}{99}
\title[On the Prym--Green conjecture in genus 16]{On the Prym--Green conjecture in genus 16}
\author[H.\,L.~Truong]{Hoang Le Truong}
\address{Institute for Artificial Intelligence, VNU University of Engineering and Technology, Hanoi, Vietnam}
\email{hltruong@vnu.edu.vn, truonghoangle@gmail.com}
\hypersetup{pdftitle={On the Prym\textendash Green conjecture in genus 16},pdfauthor={Hoang Le Truong}}
\thanks{The author used ChatGPT (OpenAI) to assist with drafting, revision and computational checks. The author takes responsibility for the content of the paper.}
\date{}

\begin{document}
\begin{abstract}
Let $C$ be a general curve of genus $16$. For every line bundle $\eta$ of order two on $C$, the Koszul groups $K_{5,2}$ and $K_{6,1}$ of $\omega_C\otimes\eta$ have dimension one. This disproves the Prym--Green conjecture in genus $16$. The proof uses the action of inversion on a determinantal ideal on the universal Jacobian. We also describe a component of the locus where the dimension rises to two and answer a question of Colombo, Farkas, Verra and Voisin in genus $8$.
\end{abstract}
\maketitle

\section{Introduction}

Let $C$ be a smooth complex projective curve of genus $g\ge6$. A line bundle $\eta$ of order two on $C$ defines an \'etale double cover of $C$. The anti-invariant differentials on the cover form the space of sections of $L_\eta=\omega_C\otimes\eta$ \cite{Mum}.

Write $K_{p,q}(C,L)$ for the Koszul cohomology of the section ring of $L$ over $\Sym H^0(C,L)$ \cite{Gr}. The Prym--Green conjecture \cite[Conjecture~0.7]{FL} predicts that, for a general pair $(C,\eta)$,
\[
 K_{i,2}(C,L_\eta)=0\quad\text{if}\quad 2i+6\le g.
\]
In genus $16$ the last of these vanishings fails by one.

\begin{mainresult}\label{main}
Let $C$ be a general curve of genus $16$. For every $\eta\ne\OO_C$ in $\Pic^0(C)[2]$ one has
\[
 \dim K_{5,2}(C,L_\eta)=\dim K_{6,1}(C,L_\eta)=1.
\]
\end{mainresult}

Farkas and Kemeny proved the conjecture in odd genus \cite{FK,FKall}. In even genus Chiodo, Eisenbud, Farkas and Schreyer \cite[Proposition~4.4]{CEFS} proved it up to genus $18$, apart from $8$ and $16$. Payne and Willwacher \cite[Theorem~1.1]{PW} proved it in even genera from $20$ to $30$. The failure in genus $8$ is due to Colombo, Farkas, Verra and Voisin \cite[Theorem~1]{CFVV}.

By semicontinuity, one example with $\dim K_{5,2}=1$ would give the upper bound in Theorem~\ref{main}. How can one obtain the lower bound from a single example?

We let the twist vary. Suppose $g=2m$. Let $\JJ_g$ denote the open part of the universal Jacobian formed by the pairs $(C,\beta)$ with $\beta\ne\OO_C$ and $L_\beta=\omega_C\otimes\beta$ globally generated. Locally on $\JJ_g$ there is a square matrix $M$ whose kernel and cokernel at $(C,\beta)$ are
\[
 K_{m-2,1}(C,L_\beta)\qquad\text{and}\qquad
 K_{m-3,2}(C,L_\beta),
\]
respectively. Its determinant generates an ideal $\II_g$ independent of the choices. We prove that inversion $\iota:\beta\mapsto\beta^{-1}$ preserves $\II_g$ (Corollary~\ref{ideal}). To keep track of multiplicities we compare the lengths of the two cokernels over $k[t]/(t^n)$ for every $n$.

In genus $8$ this answers Question~31 of \cite{CFVV}. Let $\mathcal P^{14}_8$ parametrize pairs $(C,L)$ with $C$ of genus $8$, $\deg L=14$ and $L\ne\omega_C$. Let $\Kosz$ be the divisor $K_{1,2}(C,L)\ne0$, with the multiplicities given by the determinant on the globally generated locus and extended by closure. The involution $\tau(L)=\omega_C^{\otimes2}\otimes L^{-1}$ preserves a family in $\Kosz$ by \cite[Lemma~30]{CFVV}.

\begin{mainresult}\label{eight}
One has $\tau^*\Kosz=\Kosz$ as divisors on $\mathcal P^{14}_8$.
\end{mainresult}

Let $\RR_g\to\mathcal M_g$ be the finite \'etale cover of nonzero points of order two. Then $\RR_g^\circ=\RR_g\cap\JJ_g$ is the fixed locus of $\iota$. We work on the moduli stack of smooth curves, using relative Picard schemes on \'etale charts.

Return to genus $16$. At a fixed point, a local equation of an invariant divisor may be chosen even or odd. An odd equation vanishes on the fixed locus. We are thus led to determine a sign.

Suppose $M$ has corank two at a fixed point. Elimination leaves a $2\times2$ block which vanishes there. The quadratic term of its determinant is the determinant of its linear part. Look for a mixed term in two directions, one tangent to $\RR_{16}^\circ$, the other tangent to the Jacobian of the fixed curve. Inversion fixes the first direction and reverses the second. A nonzero mixed term thus forces the equation to be odd. It also implies that some entry of the block has nonzero derivative in the first direction. Hence the block has generic rank one on the fixed locus.

It remains to find a point of corank two. Take disjoint reduced divisors $D_0,D_1$ of degree seven with $2D_0\sim2D_1$ and $D_0\not\sim D_1$. The two differences represent the same point
\[
 \eta=\OO_C(D_1-D_0)=\OO_C(D_0-D_1).
\]
Under the hypotheses of Lemma~\ref{cycles}, each $D_i$ spans a $5$-plane in the Prym-canonical image. The two orderings of the divisors give distinct lines in $K_{5,2}(C,L_\eta)^\vee$. We construct a rational curve with sixteen nodes over $\FF_{97}$ for which these lines span the dual and the mixed term is nonzero. Both properties persist when we lift the curve to characteristic zero and smooth it subject to $2D_0\sim2D_1$.

Varying the marked curve gives a component of the locus where the dimension jumps.

\begin{mainresult}\label{jump}
The ideal $\II_{16}$ defines an invariant effective Cartier divisor $\mathcal D$ on $\JJ_{16}$ containing $\RR_{16}^\circ$. The determinantal locus
\[
 \{(C,\eta)\in\RR_{16}^\circ\mid \dim K_{5,2}(C,L_\eta)\ge2\}
\]
has a generically smooth irreducible component $Z$ of codimension two. At a general point of $Z$ the dimension is two and $\eta=\OO_C(D_1-D_0)$ as above. In an \'etale neighbourhood of this point in $\RR_{16}^\circ$ the sheaf of Koszul cohomology in bidegree $(5,2)$ is isomorphic to $\OO\oplus\OO_Z$.
\end{mainresult}

The second class thus comes from torsion. Near a general point of $Z$, the divisor $\mathcal D$ is analytically the product of a smooth space and a three-dimensional ordinary double point (Corollary~\ref{transversenode}).

\section{The determinant}\label{dual}

\subsection{Reduction by a pencil}
Let $g=2m\ge6$. For a family $\pi:C\to T$ in $\JJ_g$, choose a representative of $\beta$ locally for the \'etale topology. Put
\[
 K=\omega_{C/T},\quad L=K\otimes\beta,\quad V=\pi_*L,\quad
 M_L=\ker(\pi^*V\to L),\quad
 \QQ_\beta=R^1\pi_*(L\otimes\W^{m-2}M_L).
\]
We omit pullbacks when no confusion is possible. The following calculation \cite[Section~4]{CEFS} applies also to integral nodal curves of arithmetic genus $2m$, with $\beta$ nontrivial of degree zero and $L$ globally generated on each fibre.

\begin{lemma}\label{square}
Choose locally a base-point-free pencil $\langle s,t\rangle$ in $V$. Put $W=V/\langle s,t\rangle$ and $A_2=\pi_*L^2/(sV+tV)$. The Koszul differential induces a square presentation
\begin{equation}\label{M}
 M:\frac{\W^{m-2}W\otimes W}{\W^{m-1}W}
 \longrightarrow\W^{m-3}W\otimes A_2
 \longrightarrow\QQ_\beta\longrightarrow0.
\end{equation}
It commutes with base change. On a fibre the kernel and cokernel of $M$ are $K_{m-2,1}(C,L)$ and $K_{m-3,2}(C,L)$.
\end{lemma}
\begin{proof}
On each fibre $H^1(L^j)=0$ for $j>0$. Indeed, $K\otimes L^{-j}$ is nontrivial of degree zero for $j=1$ and has negative degree for $j>1$. Thus the positive graded pieces of the section ring are locally free and commute with base change. The same holds in degree zero since the fibres are geometrically integral and proper. In the exact sequence
\[
 0\to L\otimes\W^{m-2}M_L\to L\otimes\W^{m-2}V
 \to L^2\otimes\W^{m-3}M_L\to0
\]
the direct image of the last term is the sheaf of Koszul cycles in bidegree $(m-3,2)$. The image of the middle term consists of the boundaries. Since $R^1\pi_*L=0$, their quotient is $\QQ_\beta$.

Split off the pencil in $V$ and take the Koszul homology with respect to $s,t$ first. The sequence
\[
 0\to L^{j-2}\xrightarrow{(-t,s)}(L^{j-1})^2\xrightarrow{(s,t)}L^j\to0
\]
is exact at the first two terms on taking sections. There remains only the quotient by $(s,t)$. Its graded pieces are
\[
 \OO_T,\quad W,\quad A_2\simeq R^1\pi_*\OO_C,\quad 0,\quad 0,\ \ldots
\]
by the same sequence and the vanishing just proved. Projection onto this row is a quasi-isomorphism. In total degree $m-1$ we get
\[
 \W^{m-1}W\longrightarrow\W^{m-2}W\otimes W
 \longrightarrow\W^{m-3}W\otimes A_2 .
\]
The first map is a split injection since the images of the basis wedges have disjoint supports and coefficients $\pm1$. Dividing out its image gives \eqref{M}, compatibly with base change. The ranks agree since $\rk W=2m-3$, $\rk A_2=2m$, and
\[
 (2m-3)\binom{2m-3}{m-2}-\binom{2m-3}{m-1}
 =2m\binom{2m-3}{m-3}.\qedhere
\]
\end{proof}

Replacing $L$ by $L\otimes\pi^*D$, for $D\in\Pic(T)$, replaces $\QQ_\beta$ by $\QQ_\beta\otimes D^{m-1}$. Hence its Fitting ideals descend to $\JJ_g$. They commute with base change \cite[Tag~0C3C]{Stacks}. In particular $\II_g=\Fitt_0\QQ_\beta$ is locally $(\det M)$, and $\Fitt_1\QQ_\beta$ is the ideal of the submaximal minors. Its restriction to $\RR_{16}^\circ$ defines the locus of Theorem~\ref{jump}.

\subsection{Lengths}
Write $C_d=C^{(d)}$, with $C_0=T$. On a fibre let $C_d-C_d$ be the image of $(A,B)\mapsto\OO_C(A-B)$. For $\beta\ne\OO_C$, Riemann--Roch shows that $x$ is a base point of $L_\beta$ precisely when $\beta=\OO_C(x-y)$ for some $y\in C$. Thus $\JJ_g$ is stable under inversion.

To compare orders of vanishing we shall use the conditions
\begin{equation}\label{good}
 \operatorname{gon}(C)>m,\qquad\beta\notin C_{m-1}-C_{m-1}.
\end{equation}
They hold at every point of codimension one of $\JJ_g$, on the geometric fibre. Indeed, a cover of $\PP^1$ of degree $d\le m$ has at most $2g+2d-2$ branch points. For fixed branch points there are only finitely many monodromies. The locus of such curves in $\mathcal M_g$ thus has dimension at most $2g+2d-5\le3g-5$. In each Jacobian the difference variety has dimension at most $2m-2=g-2$.

\begin{proposition}\label{length}
Let $A=k[t]/(t^n)$, where $\operatorname{char}k=0$ and $n\ge1$. Let $C$ be a smooth proper curve of genus $2m$ over $\Spec A$ and $\beta$ a line bundle of relative degree zero. If \eqref{good} holds on the geometric closed fibre, then
\[
 \ell_A\QQ_\beta=\ell_A\QQ_{\beta^{-1}}.
\]
\end{proposition}

The case $n=1$ compares dimensions. The higher values of $n$ will give the multiplicities.

\subsection{Symmetric products}
We work over $T=\Spec A$. All canonical bundles are relative. We use the method of Voisin \cite{Voi} and Ein--Lazarsfeld \cite[Lemma~1.1]{EL}, in the form involving the incidence divisor \cite[Section~2.3]{Ag}.

For a line bundle $B$ on $C$, let $B^{[d]}$ be the direct image on $C_d$ of its restriction to the universal divisor $\Delta_d\subset C\times C_d$. Put $N_{B,d}=\det B^{[d]}$ and denote by $B^{(d)}$ the symmetric descent of $B^{\boxtimes d}$. If $\mu:C_a\times C_b\to C_{a+b}$ is addition and $I_{a,b}$ the divisor of pairs having a point in common, one has
\begin{align}
 N_{K,d}&=\omega_{C_d},\qquad N_{L,d}=\omega_{C_d}\otimes\beta^{(d)},\label{can}\\
 \mu^*N_{B,a+b}&=(N_{B,a}\boxtimes N_{B,b})(-I_{a,b}).\label{add}
\end{align}
Here $N_{B,0}=\OO_T$ and $I_{a,0}=I_{0,b}=\varnothing$.

We check the formulas over $A$. Let $\rho:C^d\to C_d$ be the quotient map. The determinant of evaluation identifies $N_{B,d}$ with the alternating summand of $\rho_*B^{\boxtimes d}$ \cite[cf. Proposition~3.2]{Sh}. To see this, complete at a geometric divisor and trivialize $B$ near its support. At a point of multiplicity $r$ choose a parameter $z$. The universal divisor there is defined by a monic polynomial of degree $r$. The determinant of evaluation of $1,z,\ldots,z^{r-1}$ is
\[
 \prod_{i<j}(z_j-z_i).
\]
It generates the alternating series over the symmetric ones. Indeed this holds over $\mathbf Q$ in each homogeneous degree, hence over $A$. Take the product over the support of the divisor and use faithful flatness of completion.

The elementary symmetric functions are relative coordinates on the completed symmetric product. Their Jacobian is the same determinant, up to sign. This gives $N_{K,d}=\omega_{C_d}$. A change of frame of $\beta$ by $u$ multiplies the determinant by the symmetric unit $\prod_i u(z_i)$. This accounts for $\beta^{(d)}$ in \eqref{can}. Under addition the cross factors of the determinant give the resultant defining $I_{a,b}$, which proves \eqref{add}.

For the structure maps $p:C\to T$ and $p_d:C_d\to T$ we thus have
\begin{equation}\label{kun}
 Rp_{d*}N_{B,d}\simeq\mathbf L\W^d Rp_*B.
\end{equation}
Indeed, take the alternating summand in the relative K\"unneth formula \cite[Tag~0FLN]{Stacks}, with the usual signs for graded tensor products. The fibre powers are flat over $T$ and the alternating projector is defined over $A$ since $d!$ is invertible. Derived base change thus preserves \eqref{kun}. Over $C_b$ we may replace $B$ by $B(-\Delta_b)$. The inclusion in $B$ gives
\[
 N_{B,d}(-I_{d,b})\hookrightarrow N_{B,d}
 \quad\text{on } C_d\times C_b,
\]
since on the ordered product one multiplies the $d$ equations of incidence.

\subsection{The two projections}
Put $X=C_m$. For $0\le a\le m-1$ set
\[
 T_a=T_a(\beta)=\RG(C_a\times X,(N_{K,a}\boxtimes N_{L,m})(-I_{a,m})).
\]
We suppress constant factors which are free of rank one over $A$.

\emph{Projection on $X$.}
Let $p:C\times X\to X$ be the projection and put $P=Rp_*K(-\Delta_m)$. By \eqref{kun},
\[
 T_a=\RG(X,\mathbf L\W^a P\otimes N_{L,m}).
\]
Every effective divisor $D$ of degree $m$ on the geometric closed fibre has $h^0(D)=1$ by \eqref{good}. Hence canonical evaluation is surjective at $D$, by Riemann--Roch. By Nakayama's lemma we have an exact sequence
\[
 0\to E\to H^0(C,K)\otimes_A\OO_X\to K^{[m]}\to0.
\]
The restriction sequence gives $\mathcal H^0(P)=E$ and $\mathcal H^1(P)=H^1(C,K)\otimes_A\OO_X=\OO_X$ by trace.

Thus $\rk E=m=\dim(X/T)$ and, up to a constant factor, $\det E=\omega_X^{-1}$ by \eqref{can}. Put $F_a(\beta)=\W^a E\otimes N_{L,m}$. We obtain
\begin{equation}\label{pair}
 F_{m-1}(\beta)\simeq E^\vee\otimes\beta^{(m)},\qquad
 F_{m-1}(\beta)^\vee\otimes\omega_X\simeq F_1(\beta^{-1}).
\end{equation}

\begin{lemma}\label{triangle}
For $1\le a\le m-1$ there is an exact triangle
\[
 \RG(X,F_a(\beta))\longrightarrow T_a\longrightarrow T_{a-1}[-1]
 \longrightarrow\RG(X,F_a(\beta))[1].
\]
\end{lemma}
\begin{proof}
Represent $P$ in degrees $0,1$ by vector bundles $[B^0\xrightarrow{d}B^1]$. One may take
\[
 B^0=p_*(B(H)),\qquad B^1=p_*(B(H)|_{H\times X}),\qquad B=K(-\Delta_m),
\]
where $H$ is a relative effective divisor on $C$ of degree $>m$. Such an $H$ is supplied by a section of a high power of $K$ nonzero on the closed fibre. We have $R^1p_*B(H)=0$.

Let $q:B^1\to\OO_X$ be the trace quotient. The exterior power complex $K_a^\bullet$ has terms
\[
 K_a^j=\W^{a-j}B^0\otimes\Sym^j B^1.
\]
Its differential moves the $i$th exterior factor to the symmetric power by $d$, with sign $(-1)^{i-1}$. Contraction by $q$ on the symmetric factor commutes with multiplication by $d(B^0)$ since $qd=0$. Multiplied in degree $j>0$ by $(-1)^{j-1}$ and taken to be zero in degree zero, it defines a map
\[
 K_a^\bullet\longrightarrow K_{a-1}^\bullet[-1].
\]
Locally choose $e$ with $q(e)=1$. Contraction is $\partial/\partial e$ on $\Sym(\ker q)[e]$, hence is surjective in positive degrees. The kernel complex is the exterior power complex of $[B^0\to\ker q]$. The latter map is locally split surjective with kernel $E$. Thus the kernel complex resolves $\W^a E$. Tensor with $N_{L,m}$ and take derived sections.
\end{proof}

\emph{Projection on $C_a$.}
For an effective divisor $D$ of degree $a$ on the geometric closed fibre we have
\[
 H^1(L(-D))^\vee=H^0(\beta^{-1}(D))=0.
\]
Otherwise $\beta=\OO(D-D')$ with $D'$ effective, contrary to \eqref{good} after adding the same divisor to $D$ and $D'$. Hence
\[
 M_a=\ker(V\otimes\OO_{C_a}\to L^{[a]})
\]
is locally free of rank $2m-1-a$, with fibres $H^0(L(-D))$. In particular $M_0=V$, $M_1=M_L$. This time \eqref{kun} gives
\[
 T_a=\RG(C_a,\omega_{C_a}\otimes\W^m M_a).
\]
Since $\det M_a=N_{L,a}^{-1}$ up to a constant factor, relative duality \cite[Tag~0BRT]{Stacks} gives
\[
 T_a\simeq\RH_A(S_a,A)[-a],\qquad
 S_a=\RG(C_a,N_{L,a}\otimes\W^{m-1-a}M_a).
\]
Taking the coefficient of $t^{n-1}$ in a product identifies $A$ with its $k$-dual. Hence $\operatorname{Hom}_A(-,A)$ is exact on finite modules and preserves length. In particular,
\begin{equation}\label{lengthid}
 \ell_A H^i(T_a)=\ell_A H^{a-i}(S_a).
\end{equation}

Put $b=m-1-a$. By \eqref{add} and \eqref{kun}, the derived direct image of $\mu^*N_{L,m-1}$ under $C_a\times C_b\to C_a$ is $N_{L,a}\otimes\W^b M_a$ in degree zero. Interchanging the factors gives
\[
 S_a\simeq\RG(C_a\times C_b,\mu^*N_{L,m-1})\simeq S_b.
\]
\newpage
\begin{proof}[Proof of Proposition~\ref{length}]
We use Lemma~\ref{triangle} twice.

\emph{The case $a=1$.} We claim that
\[
 \ell_A H^1(X,F_1(\beta))=\ell_A\QQ_\beta.
\]
The map $T_1\to T_0[-1]$ is the composite
\[
 T_1\longrightarrow\RG(C,K)\otimes_A\W^m V
 \xrightarrow{\operatorname{tr}\otimes1}(\W^m V)[-1].
\]
Indeed, on $X$ the inclusion $K(-\Delta_m)\hookrightarrow K$ followed by the trace induces the quotient of Lemma~\ref{triangle}. To see this, note that truncation gives
\[
 \operatorname{Hom}_{D(X)}(P,\OO_X[-1])
 =\operatorname{Hom}_X(\mathcal H^1(P),\OO_X)
\]
and the two maps on $\mathcal H^1$ agree. On $C$ the first arrow is induced by $K\otimes\W^m M_L\hookrightarrow K\otimes\W^m V$, by functoriality of \eqref{kun}.

The composite is surjective on $H^1$. It suffices to check this on the geometric closed fibre, since top cohomology commutes with base change. The dual map is
\[
 \W^m V^\vee\longrightarrow H^0(C,\W^m M_L^\vee).
\]
An element of the kernel restricts to zero on each hyperplane $\ker(V\to L_x)$. It is therefore divisible in the exterior algebra by every evaluation form. These forms span $V^\vee$, since a section vanishing everywhere is zero. Choosing a basis among them gives the assertion, as $m<\dim V$.

As $T_0=\W^m V$ in degree zero, the triangle gives
\[
 0\to H^1(X,F_1(\beta))\to H^1(T_1)\to\W^m V\to0.
\]
Put $B=L\otimes\W^{m-2}M_L$. Then $S_1=\RG(C,B)$ and $H^1(S_1)=\QQ_\beta$. On the closed fibre $\rk M_L=2m-2$ and $\deg M_L=-(4m-2)$. Hence
\[
 \chi(B_k)=(2m-1)\left[\binom{2m-2}{m-2}-2\binom{2m-3}{m-3}\right]
 =\binom{2m-1}{m}.
\]
By \eqref{lengthid}, $\ell_A H^1(T_1)=\ell_A H^0(S_1)$. The last term of the short exact sequence has length $n\chi(B_k)$. Since the $t$-adic filtration of $B$ has $n$ quotients isomorphic to $B_k$, we obtain
\[
 \ell_A H^1(X,F_1(\beta))=\ell_A H^0(S_1)-n\chi(B_k)=\ell_A H^1(S_1)=\ell_A\QQ_\beta.
\]

\emph{The case $a=m-1$.} Since $S_{m-1}\simeq S_0=\W^{m-1}V$, the complex $T_{m-1}$ is concentrated in degree $m-1$. In particular $H^{m-2}(T_{m-1})=0$. The exact sequence of the triangle gives an injection
\[
 H^{m-3}(T_{m-2})\hookrightarrow H^{m-1}(X,F_{m-1}(\beta)).
\]
By \eqref{lengthid} the source has length $\ell_A H^1(S_{m-2})=\ell_A H^1(S_1)=\ell_A\QQ_\beta$. By duality on $X$, \eqref{pair} and the case $a=1$, the target has length
\[
 \ell_A H^1(X,F_1(\beta^{-1}))=\ell_A\QQ_{\beta^{-1}} .
\]
Thus $\ell_A\QQ_\beta\le\ell_A\QQ_{\beta^{-1}}$. Replacing $\beta$ by $\beta^{-1}$ gives the reverse inequality, since \eqref{good} is invariant under inversion.
\end{proof}

\begin{corollary}\label{ideal}
For $g$ even, $g\ge6$, one has $\iota^*\II_g=\II_g$ on $\JJ_g$.
\end{corollary}
\begin{proof}
The space $\JJ_g$ is smooth and irreducible. If the determinant vanishes generically, both ideals are zero. Otherwise we need only compare their orders in codimension one. Indeed, by normality the quotient of two local equations and its inverse are regular if they have no poles in codimension one.

At such a point pass to an \'etale chart carrying $\beta$ and complete the local ring. This preserves the valuation and gives a ring $k[[t]]$ of equal characteristic zero. Condition \eqref{good} holds on the geometric closed fibre. Let $t^{e_j}$ be the elementary divisors of $M$. For $n\ge\max e_j$ one has
\[
 \operatorname{ord}_t\det M
 =\sum_j\min(n,e_j)
 =\ell_{k[[t]]}(\QQ_\beta/t^n\QQ_\beta).
\]
By Lemma~\ref{square} the last module is the cokernel over $k[t]/(t^n)$. Take $n$ large enough for both twists. Proposition~\ref{length} gives the equality of orders.
\end{proof}

In particular the equality of ideals holds also along $C_{m-1}-C_{m-1}$ in $\JJ_g$, where the length argument does not apply directly.

\subsection{Differences of divisors}\label{g8proof}
Let $C$ be an integral curve of arithmetic genus $2m$, smooth or nodal. As in Lemma~\ref{square}, we assume $\beta\ne\OO_C$ of degree zero and $L=K\otimes\beta$ globally generated.

\begin{lemma}\label{difference}
Suppose $\beta=\OO_C(A-B)$, where $A,B$ are effective divisors of degree $m-1$ in the smooth locus. Every subspace $U$ of dimension $m+1$ in $H^0(C,L(-A))$ defines a line in $K_{m-3,2}(C,L)^\vee$.
\end{lemma}
\begin{proof}
There are such subspaces, for
\[
 h^0(L(-A))=h^0(K(-B))=m+h^0(B).
\]
Put $V=H^0(C,L)$. Since $\det M_L=\det V\otimes L^{-1}$, Lemma~\ref{square} and duality give
\[
 K_{m-3,2}(C,L)^\vee=H^0(C,K\otimes\W^m M_L)\otimes(\det V)^\vee.
\]
The first factor is the kernel of
\[
 \W^m V\otimes H^0(K)\longrightarrow\W^{m-1}V\otimes H^0(K\otimes L).
\]
Now $U$ maps both to $V$ and to $H^0(K)$, the second map being multiplication by the canonical section $\sigma_B$ of $\OO_C(B)$ on $K(-B)$. For a basis $(u_j)$ of $U$ put
\[
 \gamma(U,B)=\sum_{j=1}^{m+1}(-1)^{j-1}
 (u_1\wedge\cdots\wedge\widehat u_j\wedge\cdots\wedge u_{m+1})
 \otimes(\sigma_Bu_j).
\]
The terms of the differential cancel in pairs. Contraction by $H^0(K)^\vee$ has image $\W^m U$, since the $\sigma_Bu_j$ are independent. Thus $\gamma(U,B)$ is nonzero. It changes by a determinant under a change of basis, as required.
\end{proof}

\begin{proof}[Proof of Theorem~\ref{eight}]
Write $L=K\otimes\beta$. Then $\tau$ becomes $\iota$. On $\JJ_8$ the map \eqref{M} is
\[
 (\W^2W\otimes W)/\W^3W\longrightarrow W\otimes A_2,
 \qquad \dim W=5,\quad \dim A_2=8.
\]
It has order $40$ and cokernel $K_{1,2}(C,L)$ on each fibre. It is generically invertible \cite[Proposition~8]{CFVV}, as also follows from \cite[Proposition~4.4]{CEFS} for $(g,\ell)=(8,3)$.

On the projectively normal locus put $I_j=\ker(\Sym^j V\to\pi_*L^j)$. The matrix of \cite[Section~2, (2.3)]{CFVV} represents $V\otimes I_2\to I_3$ and has order $49$. Its cokernel is again $\QQ_\beta$. Indeed, lift a cycle in $V\otimes\pi_*L^2$ to $V\otimes\Sym^2 V$ and multiply. This gives a cubic in $I_3$, well defined modulo $VI_2$. Every such cubic occurs. A boundary maps to zero. Conversely, if the cubic belongs to $VI_2$, change the lift so that its product is zero. The kernel of multiplication on $V\otimes\Sym^2 V$ is the image of $\W^2 V\otimes V$. The cycle is therefore a boundary. Hence both determinants generate the same Fitting ideal.

Corollary~\ref{ideal} gives the equality on $\JJ_8$. By Section~2.2 the omitted locus in each fibre is $(C-C)\setminus\{\OO_C\}$. It is stable under inversion and has codimension at least six. The equality of divisors follows by closure.

It remains to check that the support of this closure agrees with the nonvanishing locus at the omitted points. Put $\Sigma=C_3-C_3$. This is an irreducible variety of dimension six. Indeed, choose six points imposing independent conditions on canonical forms and divide them into two triples. The difference map has rank six there, since the transpose of its differential is signed canonical evaluation \cite[Chapter~I]{ACGH}. By Lemma~\ref{difference}, $\Sigma\setminus(C-C)$ lies in $\Kosz$. Its closure contains every omitted point.

Now let $x$ be a base point of $L$. Every product in $V\cdot H^0(L^2)$ vanishes at $x$. But $H^1(L^3(-x))=0$, since $\deg L^3(-x)=41>2g-2$. Thus $H^0(L^3)\to L^3|_x$ is onto and $K_{0,3}\ne0$. The terms of the degree-three Koszul complex have dimensions $35,147,147,35$ and the first map is injective. Taking the Euler characteristic gives $\dim K_{1,2}=\dim K_{2,1}+\dim K_{0,3}>0$.
\end{proof}

\section{The sign}\label{local}

Henceforth $g=16$. The matrix in \eqref{M} has order $16\binom{13}{5}=20\,592$. Write $\JJ=\JJ_{16}$, $\II=\II_{16}$. If $p=(C,\eta)\in\RR_{16}^\circ$, the eigenspaces of $d\iota_p$ give
\[
 T_p\JJ=T^+\oplus T^-,\qquad
 T^+=T_p\RR_{16}^\circ,\qquad T^-=H^1(C,\OO_C).
\]
Indeed $\RR_{16}^\circ$ is \'etale over $\mathcal M_{16}$ and $\iota$ acts by $-1$ on the tangent space of the fibre.

Let $D$ be the intrinsic derivative of $M$ at $p$, i.e.
\[
 D:T_p\JJ\longrightarrow\operatorname{Hom}(\ker M_p,\cok M_p),
 \qquad D_\xi(h)=[(\partial_\xi M)h].
\]
This is the normal component of the differential of the matrix map along the stratum of fixed rank \cite[Chapter~II]{ACGH}. A change of frames contributes terms $AM_p+M_pB$ which disappear in the formula.

Suppose $M_p$ has corank two. Choose bases of the kernel and cokernel. Put
\[
 q(\xi)=\det D_\xi,\qquad b(v,z)=q(v+z)-q(v)-q(z).
\]
Both forms are defined up to the same nonzero factor.

\begin{proposition}\label{sign}
Let $p\in\RR_{16}^\circ$ be a point where $M_p$ has corank two. Suppose $b(v,z)\ne0$ for some $v\in T^+$ and $z\in T^-$. Then $\II$ defines an effective Cartier divisor containing $\RR_{16}^\circ$, and $M$ has generic corank one on $\RR_{16}^\circ$.

Suppose further that $\lambda D_v,\lambda D_w$ are linearly independent for some $w\in T^+$ and $\lambda\in(\cok M_p)^\vee$. Let $A$ be the local ring at $p$ on an \'etale chart of $\RR_{16}^\circ$. There are two members $x,y$ of a regular system of parameters of $A$ such that
\[
 (\QQ_\eta)_p\simeq A\oplus A/(x,y),\qquad \Fitt_1((\QQ_\eta)_p)=(x,y).
\]
\end{proposition}
\begin{proof}
Work over an \'etale chart of $\mathcal M_{16}$ so that inversion acts on the chart of the Jacobian. Eliminating an invertible minor of order $20\,590$ gives
\[
 M\sim I_{20\,590}\oplus\widetilde G,\qquad
 \widetilde G(p)=0,\quad d\widetilde G_p=D
\]
in the induced bases. The quadratic term of $f=\det\widetilde G$ is $q$, which is nonzero by hypothesis. Hence $f$ is a nonzero local generator of $\II$. Since $\JJ$ is smooth and irreducible, $\II$ defines an effective Cartier divisor.

Write $\iota^*f=uf$, with $u$ a unit (Corollary~\ref{ideal}). Taking quadratic terms and polarizing gives
\[
 u(p)b(v,z)=b(v,-z)=-b(v,z).
\]
Since $b(v,z)\ne0$, we have $u(p)=-1$. Thus $(1-u)/2$ is a unit, and $(f-\iota^*f)/2$ is another generator. It is odd, hence vanishes on the fixed locus.

On this locus $\det\widetilde G=0$. Since $D_v\ne0$, some entry of $\widetilde G$ has nonzero derivative along $v$. Hence $\widetilde G$ has generic rank one near $p$ on the fixed locus. The mapping class group acts transitively on nonzero two-torsion classes by surjectivity of its symplectic representation \cite[Chapter~6]{FM}. Thus $\RR_{16}$ is connected and smooth, hence irreducible. The two assertions follow.

Choose $\lambda$ as the first coordinate on the cokernel. Over $A$ write
\[
 G=\widetilde G|_{\RR_{16}^\circ}=\begin{pmatrix}x&y\\a&c\end{pmatrix}.
\]
By hypothesis $dx,dy$ are independent. Thus $x,y$ are part of a regular system of parameters. The equality $xc=ya$ gives $a=hx$, since $y$ is a nonzerodivisor modulo $x$. Cancelling $x$ gives $c=hy$. Subtracting $h$ times the first row from the second leaves the single row $(x,y)$ and a zero row, as required.
\end{proof}

\emph{Independence of the lift of the pencil.}
The following observation applies also to a nodal curve. Let $R=k[\delta]/(\delta^2)$ and let $C^\bullet$ be the degree-seven Koszul complex of a deformation over $R$, indexed cohomologically. The connecting map of
\[
 0\longrightarrow C_k^\bullet\xrightarrow{\ \delta\ } C^\bullet
 \longrightarrow C_k^\bullet\longrightarrow0
\]
sends a cycle to the class obtained by lifting it, applying the differential and dividing by $\delta$. For the two-term complex of Lemma~\ref{square} this is $h\mapsto[(\partial_\xi M)h]$. Projection modulo the pencil and removal of the split first arrow are quasi-isomorphisms. For two lifts of the same pencil these maps agree on the closed fibre. Functoriality of the connecting map proves the assertion.

\section{A curve with sixteen nodes}\label{example}

\subsection{Two secant planes}
A curve satisfying $(N_p)$ meets a $p$-plane in length at most $p+1$ if the intersection is finite \cite{GL,EGHP}. For $p=5$ we accordingly look for seven points spanning a $5$-plane.

Let $C$ be an integral curve of arithmetic genus $16$, smooth or nodal. Let $D_0,D_1$ be disjoint reduced divisors of degree seven in the smooth locus. Assume
\begin{equation}\label{sec}
 2D_0\sim2D_1,\quad \eta=\OO_C(D_1-D_0)\ne\OO_C,\quad
 h^0(D_0+D_1)=1,\quad h^0(2D_0)=2 .
\end{equation}
Put $K=\omega_C$ and $L=K\otimes\eta$.

\begin{lemma}\label{cycles}
Under \eqref{sec}, if $L$ is globally generated, each $D_i$ spans a $5$-plane under $|L|$, and the two orderings of the divisors give distinct lines in $K_{5,2}(C,L)^\vee$.
\end{lemma}
\begin{proof}
Put $A_i=H^0(C,L(-D_i))$. By \eqref{sec} we have $h^0(D_i)=1$ and $L(-D_i)\simeq K(-D_{1-i})$. Hence
\[
 \dim A_i=9,\qquad \dim(A_0\cap A_1)=h^0(K(-2D_0))=3
\]
by Riemann--Roch. The first equality gives the assertion about the spans. The tensors $\gamma_i=\gamma(A_i,D_{1-i})$ of Lemma~\ref{difference} have contraction images $\W^8 A_i$. These have zero intersection since
\[
 \W^8 A_0\cap\W^8 A_1=\W^8(A_0\cap A_1)=0,
\]
as one sees in a basis adapted to $A_0\cap A_1$.
\end{proof}

\subsection{The marked curve}
We use a rational nodal curve as in \cite[Section~4]{CEFS} and \cite{PW} (for binary curves see \cite{CF}). On the normalization we seek a function $h$, finite and nonzero at the branches, such that $h^2$ is regular at every node and $h$ takes opposite values at some pair of branches.

On $\PP^1$ over $\FF_{97}$ put $h=f/g$, where
\[
\begin{aligned}
 f(z)&=z^7+85z^6+94z^5+21z^4+46z^3+10z^2+11z+7,\\
 g(z)&=z^7+74z^6+4z^5+77z^4+27z^3+77z^2+32z+39 .
\end{aligned}
\]
Form $C$ by identifying $a_i$ with $b_i$ for $1\le i\le16$. Glue the trivial line bundle on the normalization by the rule $u(a_i)=\epsilon_i u(b_i)$ with the following data.
\[
\begin{array}{c|rrrrrrrr}
 i&1&2&3&4&5&6&7&8\\
 a_i&38&2&12&6&44&0&95&52\\
 b_i&24&7&64&88&21&57&53&68\\
 \epsilon_i&+&-&+&+&+&+&-&+\\ \midrule
 i&9&10&11&12&13&14&15&16\\
 a_i&72&11&13&18&60&16&77&43\\
 b_i&80&39&70&71&29&35&36&94\\
 \epsilon_i&-&-&-&+&-&-&-&-
\end{array}
\]
The zeros of $f$ and $g$ give $D_0$ and $D_1$, respectively. The signs define $\eta$. Let $v=\partial/\partial a_1$ and $w=\partial/\partial a_{16}$, the other branches and all signs being fixed. For $i=1,16$ let $\zeta_i$ replace $\epsilon_i$ by $\epsilon_i(1+\delta)$, where $\delta^2=0$, leaving the curve and the other gluing parameters fixed. These four deformations need not preserve \eqref{sec}.

\begin{proposition}\label{finite}
The marked curve satisfies \eqref{sec}, $L$ is globally generated and $h'(b_i)\ne0$ for every $i$. The matrix $M$ has rank $20\,590$. In the bases specified in the proof,
\begin{equation}\label{jets}
\begin{aligned}
 D_v&=\begin{pmatrix}80&73\\58&2\end{pmatrix},&
 D_w&=\begin{pmatrix}33&0\\70&0\end{pmatrix},\\
 D_{\zeta_{16}}&=\begin{pmatrix}20&0\\69&0\end{pmatrix},&
 D_{\zeta_1}&=\begin{pmatrix}62&59\\49&92\end{pmatrix}.
\end{aligned}
\end{equation}
The first rows of $D_v,D_w$ form a matrix of determinant $16$, and
\[
 \det(rD_v+sD_w+tD_{\zeta_{16}}+uD_{\zeta_1})=47rt+70su .
\]
\end{proposition}

\begin{proof}
We give the data needed to reproduce the computation. The accompanying Macaulay2 script \cite{GS,Tru26} uses FFPACK and runs by the command \verb|M2 --script Prym16.m2|.

\emph{(i) The markings.}
The $32$ points are distinct, $fg$ is squarefree and none of the points is a zero of $fg$. Substitution gives
\[
 h(a_i)=\epsilon_i h(b_i),\qquad h'(b_i)\ne0.
\]
Thus $h$ is a rational section of $\eta$ with divisor $D_0-D_1$. The signs square to $1$. Since some are negative, no nonzero constant on $\PP^1$ respects all the identifications. Hence $\eta$ has order two. For $B=fg,f^2,g^2$ the maps
\[
 \FF_{97}[z]_{\le14}\longrightarrow\FF_{97}^{16},\qquad
 u\longmapsto\big(u(a_i)B(b_i)-u(b_i)B(a_i)\big)_i
\]
have nullities $1,2,2$, respectively. These are just the conditions for $u/B$ to be regular at the nodes. Every function with poles bounded by the zero divisor of $B$ has this form. This proves \eqref{sec}.

\emph{(ii) The products.}
Put $Q=\prod_i(z-a_i)(z-b_i)$. A section of $L$ has the form $u\,dz/Q$, with $\deg u\le30$. The residue conditions are
\[
 Q'(b_i)u(a_i)+\epsilon_i Q'(a_i)u(b_i)=0.
\]
The first sixteen columns, of degrees $0,\ldots,15$, are independent. Take the unit vectors in the free coordinates, in order of decreasing degree. Denote the resulting numerators by $s,t,e_0,\ldots,e_{12}$. The polynomial $s$ is monic of degree $30$, squarefree and prime to $tQ$. In particular $s,t$ have no common zero, even at infinity.

Form the matrix whose rows are the coefficients, in degrees $0,\ldots,60$, of the products
\[
 s^2,\,st,\,se_0,\ldots,se_{12},\quad t^2,\,te_0,\ldots,te_{12}.
\]
The first $29$ columns are independent. In the right kernel take the sixteen vectors whose coordinates in positions $29,\ldots,60$ are the first sixteen unit vectors. They annihilate $sV+tV$. Their values on the $e_i e_j$ have rank $16$, so they give coordinates on $A_2$.

\emph{(iii) A minor.}
Order subsets of $\{0,\ldots,12\}$ by increasing $\sum_{i\in I}2^i$. Write $e_I$ for the wedge in increasing order. For $|I|=6$ keep the columns $e_I\otimes e_j$, $j\ge\min I$, in increasing order of $j$. Each relation attached to a seven-element set $J$ eliminates just one column, namely that with $j=\min J$, $I=J\setminus\{j\}$. Its coefficient is a unit. The column of $M$ indexed by $(I,j)$ is
\[
 \sum_{i\in I}(-1)^{\#\{u\in I:u<i\}}\,
 e_{I\setminus\{i\}}\otimes\overline{e_i e_j}.
\]

Order the rows first by the five-element subset and then by the coordinate in $A_2$. Bring to the front the columns with $0\in I$ and the rows for which the subset omits $0$ and the coordinate is among $0,\ldots,12$. Keep the order within each part. Both permutations are even and fix the last two positions. Write
\[
 M\sim\begin{pmatrix}A&D\\ E&F\end{pmatrix},\qquad S=F-EA^{-1}D .
\]
Only the deletion of $0$ contributes to $A$. Thus $A=I_{792}\otimes P_0$, where $792=\binom{12}{5}$ and $P_0$ is multiplication by $e_0$ followed by projection to the first thirteen coordinates. One finds
\[
 \det P_0=55,\qquad \det S_{J,J}=1,\qquad J=\{1,\ldots,10\,294\},
\]
numbering the $10\,296$ rows and columns of $S$ from $1$. Consequently the minor obtained by deleting the last two rows and columns of $M$ is $55^{792}=75$ in $\FF_{97}$. This gives $\rk M\ge20\,590$. Lemma~\ref{cycles} gives $\rk M\le20\,590$.

\emph{(iv) The four derivatives.}
Choose bases $H$ of the right kernel and $B$ of the left kernel, written as columns and rows respectively. Normalize the last two rows of $H$ and the last two columns of $B$ to be $I_2$. The preceding minor determines $H,B$ uniquely. Solve first with the indicated submatrix of $S$ and its transpose, lift through $A$, then undo the permutations. Direct multiplication gives $MH=BM=0$.

Both systems in (ii), for the sections and for the functionals, have the form $RJ=0$. Keep the free coordinates fixed and solve $R\dot J=-\dot R J$. Differentiate the products in (ii) and substitute in (iii). This gives \eqref{jets} by the formula $D_\xi=B(\partial_\xi M)H$. The last two assertions follow on taking determinants.
\end{proof}

\subsection{Verification by residues}
We compute \eqref{jets} once more, using $A_2\simeq H^1(\OO_C)$. Let $U$ be a product numerator and $N\,dz/Q$ a canonical differential. Since $(s,tQ)=1$, write $N=tQR+sJ$ with $\deg R<30$. Up to sign the connecting class is represented by $U/(st)$. Its pairing with the differential is
\[
 \sum_{s(c)=0}\operatorname{Res}_c\frac{UN\,dz}{stQ}
 =\sum_{s(c)=0}\frac{U(c)R(c)}{s'(c)}
 =[z^{29}]\big((UR)\bmod s\big).
\]
Both sums run over the roots of $s$ in $\overline{\FF_{97}}$. Since $s$ is squarefree, the second sum is the trace of $UR/s'$ in the finite \'etale algebra $\FF_{97}[z]/(s)$. The last equality follows by Lagrange interpolation.

Write $u=\sum_c r_c Q/(z-c)$, where $c$ now runs over the branches, $r_c=u(c)/Q'(c)$ and $\sum_c r_c=0$. For $v,w$ keep the residues fixed. For $\zeta_i$, $i=1,16$, vary only three residues, by
\[
 \dot r_{a_i}=r_{a_i},\qquad
 \dot r_{a_2}=\dot r_{b_2}=-r_{a_i}/2 .
\]
These satisfy the gluing and residue conditions since $\epsilon_2=-1$. Subtract multiples of $s$ from the derivatives to keep the coefficients of $z^{30}$ fixed. If $UR=sP+V_0$, $\deg V_0<30$, then
\[
 \begin{aligned}
 \dot R&\equiv(tQ)^{-1}\big(\dot N-(\dot tQ+t\dot Q)R-\dot sJ\big)\pmod s,\\
 \dot V_0&\equiv\dot U R+U\dot R-\dot sP\pmod s.
 \end{aligned}
\]
Take the coefficient of $z^{29}$ in $\dot V_0$. In the coordinates of (ii) this gives \eqref{jets}. The change of coordinates is needed only on the closed fibre, by Section~\ref{local}.

\section{Passage to a smooth curve}\label{lift}

We shall smooth the nodes while keeping $2D_0\sim2D_1$. The two classes of Lemma~\ref{cycles} will give one bound on the rank, the minor of Proposition~\ref{finite} the other.

\begin{lemma}\label{smoothing}
There is an irreducible family of smooth complex curves with fourteen ordered markings satisfying \eqref{sec} whose image in $\RR_{16}^\circ$ has dimension $43$. At a general point $p$ of the image, $M_p$ has corank two, both hypotheses of Proposition~\ref{sign} hold, and the intrinsic derivative
\begin{equation}\label{surj}
 D:T_p\JJ\longrightarrow\operatorname{Hom}(\ker M_p,\cok M_p)
\end{equation}
is surjective.
\end{lemma}
\begin{proof}
\emph{(i) Lifting.}
Lift the coefficients of $f,g$ and the $a_i$ to the integers displayed above. Over a finite unramified extension $\Lambda$ of $\mathbf Z_{97}$ the roots of $fg$ lift to fourteen distinct sections. Since $h'(b_i)\ne0$, Hensel's lemma gives a lift of each $b_i$ with $h(b_i)=\epsilon_i h(a_i)$. Glue the branches with the given signs. Then $2D_0\sim2D_1$ and $\eta\ne\OO_C$. The two dimensions in \eqref{sec} cannot increase by semicontinuity. They cannot decrease, since $D_0+D_1$ is effective and $2D_0,2D_1$ are distinct members of a pencil. Global generation persists.

The minor of order $20\,590$ is a unit in $\Lambda$. By Lemma~\ref{cycles} the two classes are independent also on the generic fibre. Hence the rank there is exactly $20\,590$. After elimination the remaining block vanishes over the fraction field, hence over $\Lambda$. This lifts $H$ and $B$ with their prescribed normalizations. The minors used to choose the coordinates on $V$ and $A_2$ remain units over $\Lambda[\delta]/(\delta^2)$ for each of the four deformations. Thus $B(\partial_\xi M)H$ reduces to the corresponding matrix in \eqref{jets}.

We use three numbers. The mixed coefficient $b(v,\zeta_{16})$ reduces to $47$, and the determinant of the first rows of $D_v,D_w$ to $16$. Write each matrix as a row in the order $(11,12,21,22)$. The determinant of the four rows, taken in the order $v,w,\zeta_{16},\zeta_1$, reduces to $89$. The lifted branches and markings are algebraic over $\mathbf Q$ by their defining equations. Embed the number field they generate in $\mathbf C$. All three numbers remain nonzero.

\emph{(ii) Smoothing.}
Take an \'etale chart of the stack of stable curves at the complex nodal curve with its fourteen ordered markings. Restrict to integral curves. Let $Y$ be the inverse image of the zero section of the relative Picard scheme under
\[
 (C,D_0,D_1)\longmapsto\OO_C(2D_0-2D_1).
\]
Denote by $r$ the differential of this map followed by projection to the normal space of the zero section. The relative Picard scheme is smooth of relative dimension $16$, since $H^2(C,\OO_C)=0$.

Let $P=D_0+D_1$ and let $q_i$ be the nodes. The sequence of pointed deformations \cite[Chapter~XI, Section~3]{ACG} is
\[
 0\to H^1(C,T_C(-P))\to
 \operatorname{Ext}^1_C(\Omega_C,\OO_C(-P))
 \xrightarrow{\ s\ }\bigoplus_{i=1}^{16}T^1_{q_i}\to0 .
\]
Each $T^1_{q_i}$ is the one-dimensional smoothing space of a node. The markings are smooth points. At a node $\Omega_C$ has a locally free resolution of length one, and $\mathcal{E}\!xt^1_C(\Omega_C,\OO_C(-P))$ has finite support. Hence $\operatorname{Ext}^2_C(\Omega_C,\OO_C(-P))=0$ and the pointed deformation space is smooth.

Keep the markings and the $a_i$ fixed on the normalization and vary the $b_i$. These directions span a subspace $U_b\subset\ker s$. The markings rule out infinitesimal automorphisms of $\PP^1$. On this stratum the generalized Jacobian is a torus. Trivializing the pullback of $\OO_C(2D_0-2D_1)$ by $h^2$ gives the gluing parameters from $a_i$ to $b_i$ and their logarithmic derivatives
\[
 \lambda_i=\frac{h(b_i)^2}{h(a_i)^2},\qquad
 \frac{\partial\log\lambda_i}{\partial b_j}
 =\delta_{ij}\frac{2h'(b_i)}{h(b_i)}.
\]
The determinant reduces to $76$ modulo $97$. Hence $r|_{U_b}$ is an isomorphism.

It follows that $(r,s)$ is surjective. Indeed, given $\xi$, the vector
\[
 \xi-(r|_{U_b})^{-1}r(\xi)
\]
lies in $\ker r$ and has the same image under $s$. Thus $Y$ is smooth of dimension $45+14-16=43$ at our point.

\'Etale locally at the $i$th node the equation of the family is $u_i v_i=t_i$. Surjectivity of $s|_{\ker r}$ says that $t_1,\ldots,t_{16}$ form part of a regular system of parameters on $Y$. Shrink $Y$ about our point so that it is irreducible. By properness we may also assume that all singular points of the fibres lie in the chosen neighbourhoods of the nodes. The open set $\prod_i t_i\ne0$ is therefore dense and consists of smooth curves. After a further shrinking, the markings are distinct, $\eta$ is nontrivial and $L$ is globally generated. As in (i), \eqref{sec} holds throughout $Y$.

\emph{(iii) The image of $Y$.}
On a fixed smooth curve the differential of the Abel map sends a moving point to the principal part $\dot z/z$ in a local parameter $z$ \cite[Chapter~I]{ACGH}. Thus the transpose of the differential in the markings is canonical evaluation at $P$, with weights $2$ on $D_0$ and $-2$ on $D_1$. Its rank is
\[
 h^0(K)-h^0(K(-P))=16-2=14
\]
by Riemann--Roch and \eqref{sec}. Thus no nonzero tangent vector to $Y$ moves only the markings. On the smooth-curve locus the map to $\RR_{16}^\circ$ has injective differential, so its image has dimension $43$.

\emph{(iv) The ambient differential.}
Let $S$ be an \'etale chart of the stack of integral stable curves at the unmarked curve and $\mathcal C\to S$ the corresponding family. After the induced \'etale base change on $Y$, the line bundle $\OO(D_1-D_0)$ defines a map
\[
 j:Y\longrightarrow J=\Pic^0_{\mathcal C/S}.
\]
Work near the image of the nodal point. Choose a representative of the universal class \'etale locally on $J$. Since multiplication by two is \'etale, $J[2]$ is \'etale over $S$. Along $J[2]$ the projectors $(1\pm d\iota)/2$ split $T_J$ into two subbundles. The vectors $v,w$ preserve the signs and belong to the positive summand. The vertical vectors $\zeta_{16},\zeta_1$ belong to the negative summand.

Since $H^1(L)=0$, the pencil extends locally on $J$ and remains base-point-free after shrinking. Let $\widetilde G$ be the Schur complement of the same minor. Along $Y$ the minor stays invertible near our point and Lemma~\ref{cycles} gives corank at least two. Hence $j^*\widetilde G=0$, since $Y$ is reduced. The kernel and cokernel along $Y$ are vector bundles of rank two.

We need the differential on the ambient space. On $Y$ it gives a map
\[
 j^*(d\widetilde G):j^*T_J\longrightarrow
 \mathcal{H}\!om(\ker j^*M,\cok j^*M).
\]
Its composite with $dj$ is zero. Extend the chosen bases locally and the four vectors as sections of the two summands of $j^*T_J$. These sections need not be tangent to $Y$. Evaluating the map on them gives four matrices of regular functions. Thus the three quantities in (i) are nonzero on a common open neighbourhood of the nodal point. This neighbourhood contains a dense open set of smoothings. The first two quantities give the hypotheses of Proposition~\ref{sign} and the third gives \eqref{surj}.
\end{proof}
\newpage
\subsection{Proof of Theorems~\ref{main} and~\ref{jump}}
Apply Proposition~\ref{sign} at a smooth pair supplied by Lemma~\ref{smoothing}. The invariant Cartier divisor $\mathcal D$ contains $\RR_{16}^\circ$. On a dense open subset $U\subset\RR_{16}^\circ$ the matrix $M$ has corank one. By Lemma~\ref{square} both Koszul groups have dimension one there.

Consider the finite map $\RR_{16}\to\mathcal M_{16}$. The image of $\RR_{16}\setminus U$ is closed of dimension $<45$. For a curve outside this image the assertion holds for \emph{every} nonzero point of order two. This proves Theorem~\ref{main}.

Let $Z$ be the reduced closure in $\RR_{16}^\circ$ of the image of the smooth curves of Lemma~\ref{smoothing}. It is irreducible of dimension $43$. The submaximal minors vanish on $Z$ by Lemma~\ref{cycles}. At a general point of the image they generate the ideal $(x,y)$ of Proposition~\ref{sign}. They therefore define a smooth germ of dimension $45-2=43$ containing $Z$. The two germs coincide. On an \'etale neighbourhood the same proposition gives
\[
 \Fitt_1\QQ_\eta=\mathcal I_Z,\qquad
 \QQ_\eta\simeq\OO\oplus\OO_Z.
\]
This proves Theorem~\ref{jump}.

\subsection{The local rings}
At a general point of $Z$ the dual of the fibre of $\QQ_\eta$ has dimension two. The fibre of the dual has dimension one, since $\mathcal{H}om(\OO_Z,\OO)=0$.

\begin{corollary}\label{socle}
Let $(R,\mm)$ be the completed local ring of an \'etale chart of $\RR_{16}^\circ$ at a generic point of the preimage of $Z$. With $G,h$ as in Proposition~\ref{sign},
\[
 \ker G=R(-y,x)^{\mathsf t},\qquad
 H^0_{\mm}(\cok G)=\Soc(\cok G)=(R/\mm)\,[(1,h)^{\mathsf t}].
\]
\end{corollary}
\begin{proof}
Put $e=(1,h)^{\mathsf t}$. We have $\mathfrak m=(x,y)$ and $G=e(x,y)$. Thus
\[
 G\begin{pmatrix}u\\v\end{pmatrix}=(xu+yv)e .
\]
Since $x,y$ form a regular sequence, their relations are generated by $(-y,x)^{\mathsf t}$. The image of $G$ is $\mathfrak m e$. Completing $e$ to a basis gives a free summand of rank one in the cokernel and the summand $(R/\mathfrak m)[e]$. The latter is both the torsion submodule and the socle.
\end{proof}

\begin{corollary}\label{transversenode}
At a general closed point $p$ of $Z$, on an \'etale chart,
\[
 \widehat{\OO}_{\mathcal D,p}\simeq
 \mathbf C[[a,b,c,d,t_1,\ldots,t_{57}]]/(ad-bc).
\]
Near $p$ the singular locus of $\mathcal D$, with its Jacobian scheme structure, is smooth of codimension four in $\JJ$. Its scheme-theoretic intersection with $\RR_{16}^\circ$ is $Z$ locally at $p$.
\end{corollary}
\begin{proof}
Take for $a,b,c,d$ the entries of $\widetilde G$. By \eqref{surj} their differentials are independent. They extend to a regular system of parameters on the ambient chart of dimension $45+16=61$. In these parameters a local equation of $\mathcal D$ is
\[
 \det\begin{pmatrix}a&b\\ c&d\end{pmatrix}=ad-bc=0.
\]
The submersion theorem gives the same description in analytic coordinates.

The four partial derivatives $d,-c,-b,a$ generate the ideal $(a,b,c,d)=\Fitt_1\QQ_\beta$. Its restriction to the Prym locus is $\Fitt_1\QQ_\eta=(x,y)=\mathcal I_Z$.
\end{proof}

\newpage
\subsection{The differential on a fixed curve}
Fix $C$ and consider the difference map
\[
 \delta:C_7\times C_7\longrightarrow\Pic^0(C),\qquad
 (A,B)\longmapsto\OO_C(A-B).
\]
The points $(D_1,D_0)$ and $(D_0,D_1)$ lie over $\eta$. Interchanging the factors changes the sign of the differential, so its two images coincide.

\begin{proposition}\label{vertical}
Let $p=(C,\eta)$ be a general point of $Z$ with divisors $D_0,D_1$ as in Lemma~\ref{smoothing}. The restriction of $D$ to $T^-=H^1(C,\OO_C)$ has rank two and
\[
 \ker(D|_{T^-})=\im d\delta_{(D_1,D_0)}
 =H^0(C,K_C(-D_0-D_1))^\perp\subset H^1(C,\OO_C),
\]
where the annihilator is taken under Serre duality.
\end{proposition}
\begin{proof}
By Proposition~\ref{sign} and its proof, $q\circ d\iota_p=-q$. Since $q$ is quadratic, it vanishes on each eigenspace. Thus $D(T^+)$ and $D(T^-)$ are totally isotropic for the nondegenerate determinant form on $2\times2$ matrices. Each has dimension at most two. Their sum has dimension four by \eqref{surj}. Hence each has dimension two.

By signed canonical evaluation as in Lemma~\ref{smoothing}, the common tangent image is
\[
 U=H^0(C,K_C(-D_0-D_1))^\perp,\qquad \dim U=14.
\]
It remains to show that $D_z=0$ for $z\in U$. We shall lift both rows $\gamma_0,\gamma_1$ of Lemma~\ref{cycles} along $z$.

Put $R=\mathbf C[\epsilon]/(\epsilon^2)$ and $C_R=C\times\Spec R$. Lift $z$ at $(D_1,D_0)$ to a pair of divisors $(A,B)$ on $C_R$. Set
\[
 \beta=\OO_{C_R}(A-B),\qquad K=\omega_{C_R/R},\qquad L_\beta=K\otimes\beta.
\]
Then $L_\beta(-A)=K(-B)$. Canonical evaluation at $D_0$ is onto since $h^0(D_0)=1$. It remains onto at $B$ by Nakayama's lemma. Its kernel is free of rank nine and commutes with reduction. A basis of this kernel and the canonical section of $\OO_{C_R}(B)$ give, by the formula of Lemma~\ref{difference}, a lift of the tensor $\gamma_1$.

To see that this is a lift of a row, put $\mathcal B=L_\beta\otimes\W^6 M_{L_\beta}$. By duality and Lemma~\ref{square},
\[
 H^0(C_R,\mathcal B^\vee\otimes K)
 \simeq\operatorname{Hom}_R(H^1(C_R,\mathcal B),R)
 \simeq\ker(M_R^{\mathsf t}).
\]
Here $M_R$ is the lifted presentation. For a free model $[P^0\to P^1]$ of $\RG(C_R,\mathcal B)$, the middle term is the kernel of $(P^1)^\vee\to(P^0)^\vee$. The trace pairing commutes with reduction, which sends this kernel into the kernel of the reduced map.

Trivializing the determinant line gives a row $\widetilde\gamma_1$ with $\widetilde\gamma_1M_R=0$. The other ordering gives a lift of $\gamma_0$. We can use the same matrix $M_R$ for both. Indeed the two line bundles represent the same point of the Picard scheme and $\Pic(R)=0$. Scale an isomorphism to induce the prescribed one on the closed fibre and use the same lifted pencil.

In the equations $\widetilde\gamma_i M_R=0$ take the coefficient of $\epsilon$ and restrict to $\ker M_p$. The terms $\dot\gamma_i M_p$ disappear. We obtain
\[
 \gamma_0D_z=\gamma_1D_z=0.
\]
The two rows span $(\cok M_p)^\vee$. Hence $D_z=0$. This gives $U\subset\ker(D|_{T^-})$, and both spaces have dimension $14$.
\end{proof}

\end{document}